\documentclass[11pt,a4paper,reqno]{amsart}
\usepackage[margin=28mm,top=26mm,bottom=27mm]{geometry}
\usepackage{graphicx} 
\usepackage{amssymb,mathtools,xcolor,tikz-cd}
\usepackage[hidelinks]{hyperref}
\theoremstyle{definition}
\newtheorem{theorem}{Theorem}[section]
\newtheorem{definition}[theorem]{Definition}
\newtheorem{prop}[theorem]{Proposition}
\newtheorem{lemma}[theorem]{Lemma}
\newtheorem{problem}[theorem]{Problem}
\newtheorem{corollary}{Corollary}[theorem]
\newtheorem{remark}[theorem]{Remark}

\newcommand{\projN}{\mathbb{P}^n}

\newcommand{\Z}{\mathbb{Z}}

\newcommand{\Spec}{\operatorname{Spec}}

\newcommand{\Br}{\operatorname{Br}}

\definecolor{darkgreen}{RGB}{0,100,0}

\title[Unramified differential forms and the Noether problem]{Unramified differential forms and the Noether problem in positive characteristic}
\author{Boran Erol}
\author{Domenico Valloni}
\date{}

\begin{document}
\begin{abstract}
We give a criterion for the existence of a nonzero unramified differential form on a function field of characteristic \(p\geq 5\). As an application, over every algebraically closed field of characteristic \(p\geq 5\), we construct a finite connected group scheme \(G\) such that the base of every standard versal \(G\)-torsor fails to be separably unirational and hence fails to be retract rational.
\end{abstract}
\maketitle
\section{Introduction}
Let $k$ be a perfect field of characteristic $p>0$, and let $K/k$ be a finitely generated field extension.
In this article, we give a criterion for producing nonzero unramified differential forms on $K$.
We denote by $\beta\colon\Omega^1_{K/k}=\Omega^1_{K/\mathbb F_p}\to\Br(K)[p]$ the differential Brauer symbol of Kato \cite{Kato1982}.
With the conventions of \cite[Sections~9.1--9.2]{GilleSzamuely2017}, we have $\beta(a\,db)=[ab,b)_p$ for $b\ne 0$.
The surjectivity of $\beta$ already follows from Teichmüller's theorem on cyclic algebras \cite{Teichmuller1936pAlgebren}.
We prove the following criterion.
\begin{theorem}
\label{unirationality_criterion_for_fields}
Assume that $p\geq 5$ and $n\geq 3$.
Let $a_1,\ldots,a_n\in K$ be $p$-independent.
If $\beta(a_i\,da_j)=0$ in $\Br(K)[p]$ for every $i<j$, then $0\ne da_1\wedge\cdots\wedge da_n\in\Omega^n_{K/k,\mathrm{nr}}$.
\end{theorem}
If $\Omega^j_{K/k,\mathrm{nr}}\ne 0$ for some $j>0$, then $K$ cannot be separably unirational and, in particular, cannot be retract rational.
We refer to Definition~\ref{def_of_unramified_diff_form} for the definition of $\Omega^j_{K/k,\mathrm{nr}}$.
We use this criterion to study the Noether problem in positive characteristic. We recall its formulation for finite group schemes.
\begin{problem}
Let $V$ be a finite-dimensional $k$-vector space and let $G\subseteq\mathrm{GL}(V)$ be a finite group scheme acting generically freely on $V$.
Is the normal affine variety $X=V/G$ rational over $k$?
\end{problem}
If $G$ is finite étale, the action is automatically generically free, since the fixed locus of each nonidentity element is a proper linear subspace.
For infinitesimal group schemes, faithfulness alone does not suffice.
By the no-name lemma, the stable birational class of $X$ is independent of the choice of generically free representation \cite[Section~2.1]{Otabe2025}.
Following \cite{Merkurjev2017Invariants}, we say that $BG$ is retract rational if $X$ is retract rational.
Saltman \cite{Saltman1984Noether} gave the first counterexamples to the Noether problem over algebraically closed fields, in particular over the complex numbers.
His work on the unramified Brauer group led to the study of higher unramified cohomology, introduced by Colliot-Thélène and Ojanguren \cite[Definition~1.1.1]{CTO1989}.
Unramified elements have since provided a rich source of birational invariants of smooth projective varieties (see, for example, \cite{ColliotThelene1995,ColliotTheleneSansuc2007,Merkurjev2017Invariants}).
For a finite group $G$ over $\mathbb C$, Bogomolov \cite{Bogomolov1988} described the unramified Brauer group of $\mathbb C(V)^G$ in terms of the group cohomology of $G$.
Peyre \cite{Peyre2008} later constructed counterexamples to the Noether problem using unramified cohomology in degree three.
For a broader perspective on rationality problems, we refer the reader to the papers listed at the end of the introduction to \cite{Schreieder2026}.
The idea of using differential forms in positive characteristic to study rationality goes back at least to Kollár \cite{Kollar1995Nonrational}.
Differential forms also enter the work of Ambrosi and Valloni \cite{AmbrosiValloni2025} on reduction modulo $p$ of the Noether problem for finite groups.
Here we use unramified differential forms directly on the quotient by a finite connected group scheme.
In the earliest reference we have found on the connected case, Merkurjev \cite[Introduction]{Merkurjev2017Invariants} asks whether there exists a connected, possibly nonsmooth, algebraic group $G$ over an algebraically closed field such that $BG$ is not retract rational.
Over fields of positive characteristic that are not algebraically closed, Scavia \cite[Theorem~1.2(b)]{Scavia2020Noether} gave examples with $G$ finite and connected.
More recently, Otabe \cite[Introduction and Theorems~1.2 and~1.3]{Otabe2025} singled out the finite connected case over algebraically closed fields and proved retract rationality for several families of such group schemes.
Theorem~\ref{unirationality_criterion_for_fields} allows us to construct many infinitesimal group schemes for which the Noether problem has a negative answer.
More precisely, we construct a finite connected group scheme $G$ over $k$ for which the function field $k(X)$ satisfies the hypotheses of Theorem~\ref{unirationality_criterion_for_fields}.
To our knowledge, these are the first counterexamples for finite connected group schemes over an algebraically closed field.
We state the result in terms of a projective quotient.
\begin{theorem}
\label{noether_counterexample_thm}
Let $k$ be an algebraically closed field of characteristic $p\geq 5$.
There exists a finite connected group scheme $G$ over $k$ fitting into a central extension $1\to\mu_p^3\to G\to\alpha_p^3\to 1$ and admitting a generically free linear action on $\projN_k$ for some $n$ such that $X=\projN_k/G$ is not separably unirational. In particular, $X$ is not retract rational.
\end{theorem}
Here is a brief outline of the argument.
The generic $G$-torsor induces an $\alpha_p^3$-torsor determined by three $p$-independent elements $a_1,a_2,a_3$.
The central extension forces the three pairwise differential Brauer symbols to vanish.
Theorem~\ref{unirationality_criterion_for_fields} then gives the desired result.
The paper is organized as follows.
In Section~\ref{sec:preliminaries}, we recall the facts about unramified differential forms, $p$-bases and the logarithmic filtration that we need.
In Section~\ref{sec:proof-criterion}, we prove Theorem~\ref{unirationality_criterion_for_fields}.
In Section~\ref{sec:construction}, we construct the counterexample to the Noether problem and prove Theorem~\ref{noether_counterexample_thm}.
\subsection{AI Disclosure}
The authors used GPT-6.2 Astra to arrive at the proofs of the results presented here, while they were investigating the \(p\)-torsion of the Brauer group of $ BG $ via differential forms. Significant human effort was needed to check and refine the arguments, and the paper was fully written by the authors.
\section{Preliminaries}
\label{sec:preliminaries}
\subsection{Unramified Kähler differentials}
The material in this section is implicit in the literature. We recall the definitions and arguments that provide a natural framework for our criterion.
Let $k$ be a perfect field and let $K/k$ be a finitely generated field extension. In this subsection we allow $k$ to have characteristic zero as well.
\begin{definition}\label{def_of_unramified_diff_form}
    For \(j\geq 0\), define
    \[
    \Omega^j_{K/k,\mathrm{nr}}
    :=
    \bigcap_{A\in\mathcal D_{K/k}}
    \operatorname{im}\!\left(
    \Omega^j_{A/k}\longrightarrow\Omega^j_{K/k}
    \right)
    \subseteq \Omega^j_{K/k},
    \]
where $\mathcal D_{K/k}$ is the set of geometric discrete valuation rings (DVRs) containing $k$ with fraction field $K$, in the sense of \cite[Section~1]{Merkurjev2008Unramified}.
\end{definition}
One can also define unramified differential forms by taking the intersection over all DVRs containing $k$ with fraction field $K$.
If $K$ admits a smooth proper model over $k$, the two definitions agree by Lemma~\ref{unramified_forms_on_normal_proper_models} and the valuative criterion of properness.
For the analogous distinction in unramified cohomology, see \cite[Remark~4.4]{Schreieder2021Unramified}.
Resolution of singularities over perfect fields would therefore make the distinction immaterial here.
For the recent announcement concerning resolution in positive characteristic, see Bhatt and Kollár \cite{Resolutions2026}. Our arguments do not require resolution of singularities.

\begin{lemma}
\label{unramified_forms_on_normal_proper_models}
Let $X$ be a smooth integral separated scheme of finite type over $k$ with $k(X)=K$.
Then $\Omega^j_{K/k,\mathrm{nr}}\subseteq H^0(X,\Omega^j_{X/k})$.
If $X$ is proper, then $\Omega^j_{K/k,\mathrm{nr}}=H^0(X,\Omega^j_{X/k})$.
\end{lemma}
\begin{proof}
A rational section of a locally free sheaf on a normal variety is regular if and only if it is regular at every point of codimension one. This gives the inclusion.
If $X$ is proper, the generic point $\Spec K\to X$ extends to $\Spec A\to X$ for every DVR $A$ containing $k$ with fraction field $K$.
Pulling back global sections along these morphisms gives the reverse inclusion, even if we take the intersection over all such DVRs.
\end{proof}
\begin{lemma}
Let $K\hookrightarrow L$ be an extension of finitely generated fields over $k$.
Pullback of differential forms induces a homomorphism of abelian groups $\Omega^j_{K/k,\mathrm{nr}}\to\Omega^j_{L/k,\mathrm{nr}}$.
These homomorphisms are compatible with composition.
\end{lemma}
\begin{proof}
    Let \(B\subseteq L\) be a geometric DVR over \(k\), and set \(A=B\cap K\). By \cite[Proposition~1.4]{Merkurjev2008Unramified}, either \(A=K\) or \(A\) is a geometric DVR of \(K\) over \(k\). Functoriality of Kähler differentials gives the commutative square
    \[
    \begin{tikzcd}
    \Omega^j_{A/k} \arrow[r] \arrow[d] &
    \Omega^j_{K/k} \arrow[d] \\
    \Omega^j_{B/k} \arrow[r] &
    \Omega^j_{L/k}.
    \end{tikzcd}
    \]
Let $\omega\in\Omega^j_{K/k,\mathrm{nr}}$. In either case $\omega$ admits a lift $\widetilde\omega\in\Omega^j_{A/k}$.
By commutativity, the image of $\widetilde\omega$ in $\Omega^j_{B/k}$ lifts the pullback of $\omega$ to $L$.
Compatibility with composition follows from functoriality.
\end{proof}
Unramified differential forms give a particularly strong obstruction to rationality. In fact, a nonzero form of positive degree even rules out separable unirationality.
The following argument adapts the proof of \cite[Theorem~1.52 and Remark~1.54]{KollarSmithCorti2004} to function fields.
\begin{lemma}\label{unramified_forms_obstruct_unirationality}
    Let $K/k$ be a finitely generated field extension. If
    $\Omega^j_{K/k,\mathrm{nr}}\ne 0$ for some $j\ge 1$, then $K$
    is not separably unirational over $k$.
\end{lemma}
\begin{proof}
    Suppose that $K$ is separably unirational over $k$. Then there is a
    $k$-embedding $K\hookrightarrow L=k(t_1,\ldots,t_n)$ such that
    $L/K$ is separable. The induced map
    $L\otimes_K\Omega^1_{K/k}\to\Omega^1_{L/k}$ is injective.
    Taking exterior powers shows that the pullback
    $\Omega^j_{K/k}\to\Omega^j_{L/k}$ is injective. By functoriality, the pullback takes unramified forms to unramified
    forms. Since $\mathbb{P}^n_k$ is a smooth proper model of $L$, we have
    \(\Omega^j_{L/k,\mathrm{nr}} = H^0(\mathbb{P}^n_k,\Omega^j_{\mathbb{P}^n_k/k}) = 0\)
    for every $j\ge 1$. Injectivity therefore gives
    $\Omega^j_{K/k,\mathrm{nr}}=0$, a contradiction.
\end{proof}
Recall that a retract rational variety is separably unirational.
Indeed, a retraction from an open subset of affine space has a section, so its differential is surjective along the section and hence at the generic point.
The lemma also explains a limitation of this method. On a separably unirational variety, unramified differential forms of positive degree cannot detect the failure of retract rationality.
\subsection{\texorpdfstring{$p$}{p}-bases}
From now on, $k$ is a perfect field of characteristic $p>0$.
\begin{definition}
Let $K$ be a field of characteristic $p>0$.
A \textbf{finite $p$-basis of $K$} is a set $\{x_1,\ldots,x_n\}\subseteq K$ such that the monomials $x_1^{e_1}\cdots x_n^{e_n}$ with $0\leq e_i<p$ form a basis of $K$ over $K^p$.
If these monomials are linearly independent over $K^p$, we call the set \textbf{$p$-independent}.
\end{definition}
This agrees with \cite[Tag~07P1]{stacks-project}, since $k$ is perfect in our setting and hence $k=k^p\subseteq K^p$.
We write $\underline e=(e_1,\ldots,e_n)$ for an element of $E=\{0,\ldots,p-1\}^n$ and set $x^{\underline e}=x_1^{e_1}\cdots x_n^{e_n}$.
We recall two consequences of \cite[Tag~07P2]{stacks-project}.
\begin{lemma}\label{p_basis_iff_basis_of_Kahler_diffs}
The elements $a_1,\ldots,a_n$ form a $p$-basis of $K$ if and only if $da_1,\ldots,da_n$ form a $K$-basis of $\Omega^1_{K/k}$.
\end{lemma}
\begin{lemma}\label{p_independence_and_n_form}
The elements $a_1,\ldots,a_n$ are $p$-independent if and only if $da_1,\ldots,da_n$ are linearly independent over $K$.
\end{lemma}
\subsection{Logarithmic filtration of Kähler differentials}
Let $K/k$ be a finitely generated field extension.
Fix a geometric DVR $k\subseteq R\subseteq K$ with fraction field $K$, and let $v\colon K^\times\to\Z$ be the associated valuation. We put $v(0)=+\infty$.
By \cite[Proposition~1.7]{Merkurjev2008Unramified}, there is a normal model $X$ of $K/k$ and a point $x\in X$ of codimension one such that $R=\mathcal O_{X,x}$.
Since $k$ is perfect, the regular locus of $X$ coincides with its smooth locus over $k$ \cite[Tag~0B8X]{stacks-project}.
This locus contains $x$, so we may replace $X$ by its smooth locus and assume that $X$ is smooth.
Let $D$ be the prime divisor with generic point $x$ and set $n=\operatorname{trdeg}_k K$.
The residue field $\kappa$ of $R$ has transcendence degree $n-1$ over $k$.
Choose a $p$-basis $\overline{y_2},\ldots,\overline{y_n}$ of $\kappa$ and lift it to elements $y_2,\ldots,y_n$ of $R$.
Each $y_i$ is a unit since its image in $\kappa$ is nonzero.
Let $t$ be a uniformizer of $R$ and set $y_1=t$. We use $t$ or $y_1$ according to the context.
\begin{lemma}\label{no_cancellation}
    For every family \((a_{\underline e})_{\underline e\in E}\) of elements of \(K\) with at least one nonzero coefficient,
    \[
    v\!\left(\sum_{\underline e\in E}a_{\underline e}^{p}y^{\underline e}\right)
    =
    \min_{\substack{\underline e\in E\\a_{\underline e}\ne 0}}
    v\!\left(a_{\underline e}^{p}y^{\underline e}\right)
    =
    \min_{\substack{\underline e\in E\\a_{\underline e}\ne 0}}
\bigl(p\,v(a_{\underline e})+e_1\bigr).
    \]
\end{lemma}
\begin{proof}
Write $x=\sum_{\underline e\in E}a_{\underline e}^p y^{\underline e}$.
Let $m=pq+r$, with $0\leq r<p$, be the smallest valuation of a nonzero term in this sum, and let $E_{\min}$ be the set of indices attaining this minimum.
Then $t^{-m}x\in R$. For every $\underline e\in E_{\min}$, we have $p\,v(a_{\underline e})+e_1=m$.
Since $0\leq e_1<p$, this forces $e_1=r$ and $v(a_{\underline e})=q$. Reducing modulo $t$ gives
\[
\overline{t^{-m}x}=\sum_{\underline e\in E_{\min}}
  \bigl(\overline{a_{\underline e}t^{-q}}\bigr)^p
  \overline{y_2}^{e_2}\cdots\overline{y_n}^{e_n}.
\]
Every coefficient in this sum is nonzero. Since the first exponent is fixed, the tuples $(e_2,\ldots,e_n)$ are distinct.
The monomials on the right are linearly independent over $\kappa^p$ because $\overline{y_2},\ldots,\overline{y_n}$ form a $p$-basis of $\kappa$.
Hence $\overline{t^{-m}x}\ne 0$, which proves that $v(x)=m$.
\end{proof}
\begin{corollary}
The set $\{y_1,\ldots,y_n\}$ is a $p$-basis of $K$.
\end{corollary}
\begin{proof}
Since $X$ is smooth of dimension $n$ over the perfect field $k$, its absolute Frobenius is finite flat of degree $p^n$. In particular, $[K:K^p]=p^n$.
It therefore suffices to prove $p$-independence.
If a nontrivial relation $\sum_{\underline e\in E}a_{\underline e}^p y^{\underline e}=0$ held, Lemma~\ref{no_cancellation} would give a finite valuation for the left-hand side, a contradiction.
\end{proof}
In fact, the differentials $dy_1,\ldots,dy_n$ already form a basis over $R$, as we now show.
\begin{lemma}
The elements $dy_1,\ldots,dy_n$ form an $R$-basis of $\Omega^1_{R/k}$.
\end{lemma}
\begin{proof}
Since $\Omega^1_{R/k}$ is a free $R$-module of rank $n$, Nakayama's lemma reduces the assertion to showing that the images of $dy_1,\ldots,dy_n$ form a basis of $\Omega^1_{R/k}\otimes_R\kappa$.
The differentials $d\overline{y_2},\ldots,d\overline{y_n}$ form a basis of $\Omega^1_{\kappa/k}$.
Consider the conormal sequence for $k\to R\to R/(t)=\kappa$.
    \[
    (t)/(t^2)
    \longrightarrow \Omega^1_{R/k}\otimes_R\kappa
    \longrightarrow \Omega^1_{\kappa/k}
    \longrightarrow 0.
    \]
The middle term has dimension $n$ over $\kappa$, and $\Omega^1_{\kappa/k}$ has dimension $n-1$.
Thus the kernel of the second map is one-dimensional. The first map sends the generator of $(t)/(t^2)$ to $dt\otimes 1$, which therefore spans this kernel.
Since $y_1=t$, the images of $dy_1,\ldots,dy_n$ form the required basis.
\end{proof}
\begin{definition}
We define $\Omega^1_{R/k}(\log D)$ to be the $R$-submodule of $\Omega^1_{K/k}$ generated by $\Omega^1_{R/k}$ and $\mathrm{dlog}(t)=dt/t$.
\end{definition}
The forms $\mathrm{dlog}(y_i)=dy_i/y_i$ form a $K$-basis of $\Omega^1_{K/k}$ and hence are linearly independent over $R$.
They also span $\Omega^1_{R/k}(\log D)$, since $y_1=t$ and $dy_1,\ldots,dy_n$ span $\Omega^1_{R/k}$.
Thus $\Omega^1_{R/k}(\log D)$ is free over $R$ on the same basis.
It follows that the inclusion $\Omega^1_{R/k}(\log D)\hookrightarrow\Omega^1_{K/k}$ induces an injection
$\bigwedge_R^j\Omega^1_{R/k}(\log D)\to\bigwedge_K^j\Omega^1_{K/k}=\Omega^j_{K/k}$.
We denote its image by $\Omega^j_{R/k}(\log D)$.
We can now introduce the logarithmic filtration on Kähler differentials (see, for example, \cite{majumder2025kato}).
\begin{definition}
For $m\in\Z$ and $j\geq 0$, we define $\mathrm{Fil}_m\Omega^j_{K/k}\coloneqq t^{-m}\Omega^j_{R/k}(\log D)$.
\end{definition}
The filtration is increasing, so $\mathrm{Fil}_m\Omega^j_{K/k}\subseteq\mathrm{Fil}_{m+1}\Omega^j_{K/k}$.
A form belongs to $\mathrm{Fil}_m$ precisely when all its coefficients in the basis induced by the $\mathrm{dlog}(y_i)$ have valuation at least $-m$.
In particular, $\mathrm{Fil}_0\Omega^j_{K/k}=\Omega^j_{R/k}(\log D)$, and the filtration is exhaustive, that is, $\bigcup_{m>0}\mathrm{Fil}_m\Omega^j_{K/k}=\Omega^j_{K/k}$.
\begin{definition}
For each multi-index $I=(i_1,\ldots,i_j)$ with
$1 \leq i_1 < \cdots < i_j \leq n$, write
\(\mathrm{dlog}(y_I) \coloneqq \mathrm{dlog}(y_{i_1}) \wedge \cdots \wedge \mathrm{dlog}(y_{i_j}).\)
Every $\omega\in\Omega^j_{K/k}$ has a unique expression $\omega=\sum_I a_I\,\mathrm{dlog}(y_I)$ with $a_I\in K$.
We define the logarithmic valuation of $\omega$ by
\begin{equation}
    v_{\log}(\omega) \coloneqq \min_I v(a_I),
\end{equation}
with the convention that $v_{\log}(0)=+\infty$.
\end{definition}
Let $x\in K^\times$ and write $x=t^m u$ with $m=v(x)$ and $u\in R^\times$.
Then $dx=mt^{m-1}u\,dt+t^m\,du=t^m(mu\,\mathrm{dlog}(t)+du)$.
Since $t^{-m}dx\in\Omega^1_{R/k}(\log D)$, we have $v_{\log}(dx)\geq v(x)$.
This inequality can be strict, for instance when $x$ is a $p$th power.
More generally, since the $\mathrm{dlog}(y_i)$ are closed, we have $d(\mathrm{Fil}_m\Omega^j_{K/k})\subseteq\mathrm{Fil}_m\Omega^{j+1}_{K/k}$ for every $j\geq 0$.
We now give a condition for equality in the estimate for $dx$.
\begin{lemma}\label{equality_if_zero_coeff_is_zero}
Let $x\in K^\times$ and write $x=\sum_{\underline e\in E}a_{\underline e}^p y^{\underline e}$.
If $a_{\underline 0}=0$, then $v_{\log}(dx)=v(x)$.
\end{lemma}
\begin{proof}
We have already proved that $v_{\log}(dx)\geq v(x)$. To prove the reverse inequality, we apply Lemma~\ref{no_cancellation} to the coefficients in the expansion
    \[
    dx
    = \sum_{\underline{e}\in E} a_{\underline{e}}^p y^{\underline{e}}
        \left(\sum_{i=1}^n e_i\,\mathrm{dlog}(y_i)\right)
    = \sum_{i=1}^n
        \left(\sum_{\underline{e}\in E} e_i a_{\underline{e}}^p y^{\underline{e}}\right)
        \mathrm{dlog}(y_i).
    \]
Choose $\underline e\in E$ such that $v(x)=v(a_{\underline e}^p y^{\underline e})$.
Since $a_{\underline 0}=0$, we have $\underline e\ne\underline 0$.
Choose $j$ with $e_j\ne 0$. As $e_j\in\{1,\ldots,p-1\}$, the corresponding term in the coefficient of $\mathrm{dlog}(y_j)$ still has valuation $v(x)$.
By Lemma~\ref{no_cancellation}, this term cannot cancel with the other terms of the same valuation.
Thus the coefficient has valuation $v(x)$, and $v_{\log}(dx)\leq v(x)$ as required.
\end{proof}
The wedge product respects the logarithmic filtration. For all
$r,s \in \mathbb{Z}$, we have $\mathrm{Fil}_r\Omega^i_{K/k}\wedge
\mathrm{Fil}_s\Omega^j_{K/k}
\subseteq
\mathrm{Fil}_{r+s}\Omega^{i+j}_{K/k}. $
Indeed, if $\omega \in \mathrm{Fil}_r\Omega^i_{K/k}$ and
$\eta \in \mathrm{Fil}_s\Omega^j_{K/k}$, then $t^{r+s}(\omega\wedge\eta)
= (t^r\omega)\wedge(t^s\eta)
\in \Omega^{i+j}_{R/k}(\log D). $
In terms of the logarithmic valuation, this gives
$ v_{\log}(\omega\wedge\eta)
\geq v_{\log}(\omega)+v_{\log}(\eta) $.
\section{Proof of Theorem \ref{unirationality_criterion_for_fields}}
\label{sec:proof-criterion}
Let $k$ be a perfect field of characteristic $p>0$ and let $K/k$ be a finitely generated field extension.
We now prove Theorem~\ref{unirationality_criterion_for_fields}. We recall the notation from the discussion of the logarithmic filtration.
Let $R\subseteq K$ be a geometric DVR over $k$ with fraction field $K$ and residue field $\kappa$.
Choose a smooth model $X$ of $K/k$ and a prime divisor $D\subset X$ whose local ring at its generic point is $R$.
Write $N=\operatorname{trdeg}_k K$ to distinguish the size of a $p$-basis of $K$ from the number $n$ of elements in the theorem.
Choose a $p$-basis $\overline{y_2},\ldots,\overline{y_N}$ of $\kappa$ and lifts $y_2,\ldots,y_N\in R$.
As before, we write $t$ or $y_1$ for a uniformizer of $R$ and set $E=\{0,\ldots,p-1\}^N$.
\begin{lemma}\label{pole_lemma}
Let $m\geq 0$ be an integer and let $\omega\in t^{-m}\Omega^1_{R/k}(\log D)$.
If $\beta(\omega)=0$, then $d\omega\in t^{\lceil-m/p\rceil}\Omega^2_{R/k}(\log D)$.
\end{lemma}
\begin{proof}
By \cite[Theorem~9.2.4 and Proposition~9.2.5]{GilleSzamuely2017}, there exist $f_1,\ldots,f_N,h\in K$ such that
$\omega=\sum_{i=1}^N(f_i^p-f_i)\,\mathrm{dlog}(y_i)+dh$.
Differentiating gives $d\omega=-\sum_{i=1}^N df_i\wedge\mathrm{dlog}(y_i)$.
Since $v_{\log}(\mathrm{dlog}(y_i))=0$, we obtain
$v_{\log}(d\omega)\geq\min_i v_{\log}(df_i)\geq\min_i v(f_i)$.
It therefore suffices to show that $v(f_i)\geq\lceil-m/p\rceil$ for each $i$.
Fix $i$. If $v(f_i)\geq 0$, there is nothing to prove, so assume that $v(f_i)<0$.
Let $w_i$ be the coefficient of $\mathrm{dlog}(y_i)$ in $\omega$.
By hypothesis, $v(w_i)\geq v_{\log}(\omega)\geq-m$.
To bound $v(w_i)$ from above, we examine the coefficient of $y^{\underline 0}$ in its $p$-basis expansion and apply Lemma~\ref{no_cancellation}.
The key point is that $dh$ makes no contribution to this coefficient.
Indeed, writing $h=\sum_{\underline e\in E}a_{\underline e}^p y^{\underline e}$ with $a_{\underline e}\in K$, we obtain
\[
    dh
    = \sum_{\underline{e}\in E} a_{\underline{e}}^p\,d(y^{\underline{e}})
    = \sum_{i=1}^N
    \left(\sum_{\underline{e}\in E} e_i\,a_{\underline{e}}^p y^{\underline{e}}\right)
    \mathrm{dlog}(y_i).
    \]
Every term with $e_i=0$ vanishes in the coefficient of $\mathrm{dlog}(y_i)$, in particular the term with $\underline e=\underline 0$.
It remains to examine $f_i^p-f_i$. Since $f_i^p\in K^p$, its only term is $f_i^p y^{\underline 0}$.
Write $f_i=\sum_{\underline e\in E}b_{i,\underline e}^p y^{\underline e}$ with $b_{i,\underline e}\in K$.
By Lemma~\ref{no_cancellation}, $v(f_i)\leq p\,v(b_{i,\underline 0})$.
As $v(f_i)<0$, we have $v(f_i^p)=p\,v(f_i)<v(f_i)\leq v(b_{i,\underline 0}^p)$.
Thus the coefficient $f_i^p-b_{i,\underline 0}^p$ of $y^{\underline 0}$ in $w_i$ is nonzero and has valuation $p\,v(f_i)$.
A second application of Lemma~\ref{no_cancellation} gives $p\,v(f_i)\geq v(w_i)\geq-m$, as required.
\end{proof}
\begin{remark}
The Cartier operator gives an intuitive explanation for the factor $p$ in the lemma.
For a closed form of logarithmic pole order at most $m$, the image under Cartier has logarithmic pole order at most $\lfloor m/p\rfloor$ (see \cite[Lemma~4.3.2]{majumder2025kato} for Witt vectors of length one).
In the proof, put $\tau=\sum_i f_i\,\mathrm{dlog}(y_i)$ and $\eta=\sum_i f_i^p\,\mathrm{dlog}(y_i)$.
The closed form $\eta$ represents the inverse Cartier class $C^{-1}(\tau)$ modulo exact forms.
Thus $\omega=\eta-\tau+dh$, and differentiating leaves just $d\omega=-d\tau$.
If $\tau$ has logarithmic pole order $r>0$, then $\eta$ has logarithmic pole order $pr$.
The calculation above shows why $dh$ cannot cancel the term of order $pr$ in the constant component of the $p$-basis expansion.
Consequently $pr\leq m$. The pole of $\omega$ may be larger if $dh$ contributes a term of higher order.
\end{remark}
\begin{proof}[Proof of Theorem \ref{unirationality_criterion_for_fields}]
We first note that $\beta(x\,dy)=0$ implies $\beta(y\,dx)=0$.
Indeed, $\beta$ is additive and kills exact forms, so $0=\beta(d(xy))=\beta(x\,dy)+\beta(y\,dx)$.
Thus our hypothesis for $i<j$ gives $\beta(a_i\,da_j)=0$ for every $i\ne j$.
By Lemma~\ref{p_independence_and_n_form}, the $p$-independence of $a_1,\ldots,a_n$ implies that $\omega=da_1\wedge\cdots\wedge da_n$ is nonzero.
Let $R$ be a geometric DVR over $k$ with fraction field $K$. We use the notation introduced at the beginning of this section.
Our goal is to show that $\omega\in\Omega^n_{R/k}$.
We first explain why we may assume that the coefficient of $y^{\underline 0}$ vanishes in the $p$-basis expansion of each $a_i$.
For $x\in K$, replacing $a_i$ by $a_i-x^p$ leaves $da_i$ unchanged and hence preserves $p$-independence.
It also preserves the vanishing of the symbols, since $(a_i-x^p)\,da_j=a_i\,da_j-d(x^p a_j)$ and $\beta$ kills exact forms.
Writing $a_i=\sum_{\underline e\in E} b_{i,\underline e}^p y^{\underline e}$, we may therefore replace $a_i$ by $a_i-b_{i,\underline 0}^p$.
Lemma~\ref{equality_if_zero_coeff_is_zero} now gives $v(a_i)=v_{\log}(da_i)$ for all $i$.

If $v(a_i)\geq 0$ for every $i$, all the $da_i$ are regular and we are done.
Otherwise, after relabelling, we may assume that $v_{\log}(da_1)=\min_i v_{\log}(da_i)=-m$ with $m>0$.
For $2\leq j\leq n$, we have $v_{\log}(a_1\,da_j)\geq-2m$.
Since $\beta(a_1\,da_j)=0$, Lemma~\ref{pole_lemma} gives $v_{\log}(da_1\wedge da_j)\geq\lceil-2m/p\rceil$.
It follows that $v_{\log}(t^m\,da_1\wedge da_j)\geq m+\lceil-2m/p\rceil$.
Since $v_{\log}(t^m\,da_1)=0$, at least one coefficient of $t^m\,da_1$ in the logarithmic basis is a unit.
We may therefore replace the corresponding $\mathrm{dlog}(y_i)$ by $t^m\,da_1$ and still have an $R$-basis of $\Omega^1_{R/k}(\log D)$.

Let $W$ be the $R$-span of the remaining basis elements.
Then $\Omega^1_{R/k}(\log D)=R(t^m\,da_1)\oplus W$.
We write $(da_j)_{\mid W}$ for the component of $da_j$ in $W\otimes_R K$, after extending scalars to $K$.
Wedging with the first basis element preserves the valuations of the coefficients of this component.
Thus $v_{\log}((da_j)_{\mid W})=v_{\log}(t^m\,da_1\wedge da_j)\geq m+\lceil-2m/p\rceil$. Since the components along $da_1$ disappear in the wedge product, we have $\omega=da_1\wedge(da_2)_{\mid W}\wedge\cdots\wedge(da_n)_{\mid W}$.
Consequently,
\[
\begin{aligned}
v_{\log}(\omega)
&\geq -m+(n-1)\bigl(m+\lceil-2m/p\rceil\bigr)\\
&=(n-2)m+(n-1)\lceil-2m/p\rceil
 \geq m\left(n-2-\frac{2(n-1)}p\right).
\end{aligned}
\]
The expression $m(n-2-2(n-1)/p)$ is positive precisely when $p(n-2)>2(n-1)$.
This holds for $p\geq 5$ and $n\geq 3$.
Hence $v_{\log}(\omega)>0$, so $\omega\in t\Omega^n_{R/k}(\log D)\subseteq\Omega^n_{R/k}$, as desired.
\end{proof}
\begin{remark}
The inequality $p(n-2)>2(n-1)$ also holds for $p\geq 3$ and $n\geq 5$. Thus the same argument proves the theorem in characteristic three whenever $n\geq 5$.
\end{remark}
\section{Construction of the group scheme \texorpdfstring{$G$}{G}}
\label{sec:construction}
In this last section, we apply the criterion of Theorem~\ref{unirationality_criterion_for_fields} to construct a finite connected group scheme $G$ for which the Noether problem has a negative answer.
\subsection{Preliminaries on \texorpdfstring{$\alpha_p$}{alpha-p}-torsors and morphisms to \texorpdfstring{$\mathrm{PGL}_p$}{PGL-p}}
Let $K$ be a field of characteristic $p>0$.
Recall that the sequence $0\to\alpha_p\to\mathbb G_a\xrightarrow{F}\mathbb G_a\to 0$, where $F(x)=x^p$, is exact in the fppf topology.
Since $\mathbb G_a$ is special, $H^1(K,\mathbb G_a)=0$, so $H^1(K,\alpha_p^n)\simeq(K/K^p)^n$.
For representatives $a_1,\ldots,a_n\in K$, the corresponding torsor is $\Spec(A)\to\Spec(K)$, where $A=K[T_1,\ldots,T_n]/(T_1^p-a_1,\ldots,T_n^p-a_n)$ and $\alpha_p^n$ acts by translation.
\begin{lemma}\label{alpha_p_torsors_and_p_independence}
Let $T=\Spec(A)$ be the $\alpha_p^n$-torsor just described.
Then $A$ is a field if and only if $a_1,\ldots,a_n$ are $p$-independent.
\end{lemma}
\begin{proof}
Set $E=\{0,\ldots,p-1\}^n$. The monomials $T^{\underline e}$ for $\underline e\in E$
    form a \(K\)-basis of \(A\). Given \(0\ne x\in A\), write $x=\sum_{\underline e\in E}
        c_{\underline e}T^{\underline e},
    \qquad c_{\underline e}\in K.$ Since \(T_i^p=a_i\) in \(A\), we have $
    x^p=\sum_{\underline e\in E}
        c_{\underline e}^{\,p}a^{\underline e}\in K.$ If \(a_1,\ldots,a_n\) are \(p\)-independent, then \(x^p\ne 0\). Hence \(x^{p-1}(x^p)^{-1}\) is an inverse of \(x\) in \(A\). Thus \(A\) is a field, and \(T\) is integral.
    Conversely, if \(a_1,\ldots,a_n\) are \(p\)-dependent, there is a
    nontrivial relation $\sum_{\underline e\in E}
        c_{\underline e}^{\,p}a^{\underline e}=0 $ with \(c_{\underline e}\in K\). The element
    \(x=\sum_{\underline e\in E}c_{\underline e}T^{\underline e}\)
    is nonzero by the \(K\)-linear independence of the monomials
    \(T^{\underline e}\), but \(x^p=0\). Thus \(A\) has a nonzero
    nilpotent, so \(T\) is not integral.
\end{proof}
Our next goal is to prove the following theorem.
It can be deduced from Brion's construction of the Heisenberg representation \cite[Remark~2.10(1)]{brion2013homogeneous}, together with the description of cyclic $p$-algebras in terms of Weyl algebras in \cite[Propositions~2.1 and~8.1]{wodzicki2011psymbols} and \cite[Section~1]{beli2018analogues}.
We give a direct proof for the convenience of the reader.
\begin{theorem}\label{weyl_symbol_theorem}
There exists a morphism of group schemes
$\phi\colon \alpha_p^2 \to \mathrm{PGL}_p$ defined over
$\mathbb{F}_p$ such that, for every field $K$ of characteristic
$p$, the induced map
$H^1(K,\alpha_p^2) \to H^1(K,\mathrm{PGL}_p)$
sends $(a,b)$ to $\beta(a\,db)$ under the identification of $H^1(K,\mathrm{PGL}_p)$ with the Brauer classes represented by central simple algebras of degree $p$.
\end{theorem}
\begin{definition}
Let $R$ be an $\mathbb{F}_p$-algebra and let $c,d \in R$.
The Weyl algebra associated to $c,d$ is the $R$-algebra
\[
S_{c,d}(R) = R\langle X,D\rangle/
(DX-XD-1,\ X^p-c,\ D^p-d).
\]
We omit $R$ from the notation whenever it is clear from
the context.
\end{definition}
Note that $S_{c,0} \simeq M_p(R)$. Indeed, let
$V=R[z]/(z^p-c)$ and let $X$ act on $V$ by multiplication
by $z$ and $D$ by differentiation with respect to $z$.
The defining relations of $S_{c,0}$ are satisfied, and
the elements $X^iD^j$, for $0\leq i,j<p$, span $S_{c,0}$
as an $R$-module. Their images form a basis of
$\operatorname{End}_R(V)$, as one sees by evaluating
successively on $1,z,\ldots,z^{p-1}$. At the $j$th step, $D^j(z^j)=j!$ is a unit.
More generally, over a field extension in which $d=t^p$, the generators $X,D-t$ identify $S_{c,d}$ after base change with $S_{c,0}$. Thus over a field $S_{c,d}$ is a central simple algebra of degree $p$.
\begin{definition}
Using the identification $\mathrm{PGL}_p\simeq\underline{\operatorname{Aut}}_{\mathrm{alg}}(M_p)$, we define a morphism of group schemes $\phi\colon\alpha_p^2\to\mathrm{PGL}_p$ as follows.
For every $\mathbb{F}_p$-algebra $R$, we send
$(r,s)\in\alpha_p^2(R)$ to the automorphism of
$S_{0,0}(R)\simeq M_p(R)$ given by
$X\mapsto X+r$ and $D\mapsto D-s$.
Since $r^p=s^p=0$, this assignment preserves the defining
relations. It is functorial in $R$ and compatible with
the group laws, hence defines the desired morphism.
\end{definition}
\begin{lemma}
For every $a,b\in K$, we have
$[S_{-a,b}]=\beta(a\,db)$ in $\mathrm{Br}(K)$.
\end{lemma}
\begin{proof}
If $b=0$, the assertion follows from the preceding
observation. Assume that $b\neq 0$. Recall that
$\beta(a\,db)=[ab,b)_p$, where the latter is represented
by the algebra generated by $x,y$ subject to the relations
$x^p-x=ab$, $y^p=b$ and $y^{-1}xy=x+1$
\cite[Sections~9.1--9.2]{GilleSzamuely2017}.
Consider the assignment $x\mapsto -XD$ and $y\mapsto D$.
Writing $H=XD$, we have $XH=(H-1)X$, whence
$X^nD^n=\prod_{j=0}^{n-1}(H-j)$ by induction.
Taking $n=p$, we obtain $H^p-H=X^pD^p=-ab$.
Moreover, $D^{-1}HD=H-1$. Thus the defining relations
are satisfied. Since $D$ is invertible, the elements
$-XD$ and $D$ generate $S_{-a,b}$, so the resulting
homomorphism is surjective and hence an isomorphism
by simplicity of the cyclic algebra.
\end{proof}
\begin{remark}
For a similar computation, see \cite[Proposition~8.1]{wodzicki2011psymbols} and \cite[Section~1]{beli2018analogues}.
Both use the convention $yxy^{-1}=x+1$. Replacing their Artin--Schreier generator by its negative gives our relation $y^{-1}xy=x+1$ and changes the sign of the first parameter.
This explains the appearance of $S_{-a,b}$ and our choice of signs in the definition of $\phi$.
\end{remark}
\begin{proof}[Proof of Theorem~\ref{weyl_symbol_theorem}]
For $a,b\in K$, let $T=\Spec(K[u,v]/(u^p-a,v^p-b))$ be the right $\alpha_p^2$-torsor representing the class of $(a,b)$ in $(K/K^p)^2$.
By the preceding lemma, it suffices to show that the
contracted product $T\times^{\alpha_p^2,\phi}\mathrm{PGL}_p$
is isomorphic, as a right $\mathrm{PGL}_p$-torsor, to
$\underline{\operatorname{Isom}}_{K\text{-alg}}
(M_p(K),S_{-a,b})$.
Let $R$ be a $K$-algebra and let $\alpha=(r,s)\in T(R)$.
Since $r^p=a$ and $s^p=b$, the assignment
$X\mapsto X+r$ and $D\mapsto D-s$ defines an isomorphism
$\Phi_\alpha\colon S_{0,0}(R)\to S_{-a,b}(R)$.
For every $g\in\alpha_p^2(R)$, we have
$\Phi_{\alpha\cdot g}=\Phi_\alpha\circ\phi_R(g)$.
Consequently, the assignment
$[\alpha,f]\mapsto\Phi_\alpha\circ f$
defines a morphism of right $\mathrm{PGL}_p$-torsors
from the contracted product to the above isomorphism
scheme. Since every equivariant morphism between
torsors under the same group scheme is an isomorphism,
the result follows.
\end{proof}
\subsection{The construction}
We return to an algebraically closed field $k$ of characteristic $p\geq 5$.
For $1\leq i<j\leq 3$, let $\phi_{ij}\colon\alpha_p^3\to\mathrm{PGL}_p$ be the composite of the projection onto the $i$th and $j$th factors with $\phi$.
Together these maps give a morphism $\alpha_p^3\to\mathrm{PGL}_p^3$.
Using the componentwise fppf surjection $\mathrm{SL}_p^3\to\mathrm{PGL}_p^3$, we define
\[
{
G=\alpha_p^3
\times_{(\mathrm{PGL}_p)^3}
(\mathrm{SL}_p)^3.
}
\]
There is another useful description of $G$. Consider the central extension
\[
1 \longrightarrow \mu_p^3
  \longrightarrow \mathrm{SL}_p^3
  \longrightarrow \mathrm{PGL}_p^3
  \longrightarrow 1.
\]
Pulling it back along $\alpha_p^3\to\mathrm{PGL}_p^3$ gives a central extension $1\to\mu_p^3\to G\to\alpha_p^3\to 1$.
This description also shows that $G$ is finite and connected.
Indeed, $G\to\alpha_p^3$ is a torsor under the finite connected group scheme $\mu_p^3$, and $\alpha_p^3$ is itself finite and connected.
\begin{proof}[Proof of Theorem~\ref{noether_counterexample_thm}]
Let $U\to U/G$ be a standard versal $G$-torsor.
Thus $U$ is a nonempty invariant open subset of a generically free representation $V$ on which $G$ acts freely \cite[Section~2.1]{Otabe2025}.
For instance, after embedding $G$ into $\mathrm{GL}_r$, one may take $V=M_r$ with the action by right multiplication and $U=\mathrm{GL}_r$.
The torsor defines a morphism $U/G\to BG$. Restricting to the generic point gives the following commutative diagram.
\begin{equation}\label{diagram proof}
\begin{tikzcd}
\operatorname{Spec}\bigl(k(U/G)\bigr) \arrow[r]
  & BG \arrow[r] \arrow[d]
  & B\mathrm{SL}_p^3 \arrow[d] \\
  & B\alpha_p^3 \arrow[r]
  & B\mathrm{PGL}_p^3
\end{tikzcd}
\end{equation}
Set $K=k(U/G)$.
The composite $\Spec K\to BG\to B\alpha_p^3$ determines three classes in $K/K^p$. Choose representatives $a_1,a_2,a_3\in K$.
The corresponding $\alpha_p^3$-torsor is $\Spec(k(U/\mu_p^3))\to\Spec K$.
Since $k(U/\mu_p^3)$ is a field, Lemma~\ref{alpha_p_torsors_and_p_independence} shows that $a_1,a_2,a_3$ are $p$-independent.
Moreover, $\mathrm{SL}_p$ is special \cite{reichstein2020special}, so $H^1(K,\mathrm{SL}_p)=1$.
By commutativity of \eqref{diagram proof}, the map $\Spec K\to B\mathrm{PGL}_p^3$ factors through $B\mathrm{SL}_p^3$.
The three $\mathrm{PGL}_p$-torsors are therefore trivial. By Theorem~\ref{weyl_symbol_theorem}, their Brauer classes are precisely the symbols $\beta(a_i\,da_j)$ for $i<j$.
Thus $K$ satisfies the hypotheses of Theorem~\ref{unirationality_criterion_for_fields}.
The resulting nonzero unramified $3$-form rules out separable unirationality by Lemma~\ref{unramified_forms_obstruct_unirationality}.
This argument applies to every standard versal $G$-torsor, due to the independence of the stable birational class given by the no-name lemma.
\end{proof}
\begin{remark}
The same construction gives finite connected group schemes $G_n$ fitting into central extensions of the form
    \[
    1\longrightarrow \mu_p^{\binom n2}
    \longrightarrow G_n
    \longrightarrow \alpha_p^n
\longrightarrow 1
    \]
by killing all pairwise Brauer symbols $\beta(a_i\,da_j)$.
One can ask a combinatorial question here. Which pairs suffice to ensure that the full $n$-form is unramified? What is the minimum number of symbols we need to kill?
More generally, it would be interesting to study the retract rationality of $BG$ for central extensions
    \[
    1\longrightarrow \mu_p^m
    \longrightarrow G
    \longrightarrow \alpha_p^n
    \longrightarrow 1
    \]
as $n$ and $m$ vary.
\end{remark}
\subsection{Final comments}
The fact that we detect the failure of the Noether problem by the nonvanishing of $\Omega^i_{K/k,\mathrm{nr}}$ for some $i>0$ has a strong consequence.
For the group scheme $G$ constructed above, the same obstruction persists for every finite group scheme mapping faithfully flatly onto $G$.
As we explain below, this phenomenon cannot occur in characteristic zero.
\begin{prop}
\label{surjection_makes_noether_work_for_H}
Let $H$ be a finite group scheme over $k$ admitting a faithfully flat homomorphism $H\to G$, where $G$ is the group scheme constructed above.
Then the Noether problem has a negative answer for $H$ as well.
\end{prop}
\begin{proof}
Let $U\to U/H$ be a standard versal $H$-torsor and set $K=k(U/H)$.
In diagram~\eqref{diagram proof}, replace the first arrow by the composite $\Spec K\to BH\to BG$.
Let $N$ be the kernel of $H\to G\to\alpha_p^3$.
Since both homomorphisms are faithfully flat, $H/N\simeq\alpha_p^3$.
The induced $\alpha_p^3$-torsor is the generic fibre of $U/N\to U/H$.
As $U$ is integral and $U\to U/N$ is faithfully flat, $U/N$ is integral.
Thus this generic fibre is $\Spec(k(U/N))$, and Lemma~\ref{alpha_p_torsors_and_p_independence} gives three $p$-independent elements $a_1,a_2,a_3\in K$.
As before, the factorization through $B\mathrm{SL}_p^3$ implies that $\beta(a_i\,da_j)=0$ for every $i<j$.
By Theorem~\ref{unirationality_criterion_for_fields}, $da_1\wedge da_2\wedge da_3$ is a nonzero unramified form on $K$.
The result follows from Lemma~\ref{unramified_forms_obstruct_unirationality}.
\end{proof}
In fact, the same reasoning shows that it is true whenever $BG$ is not separably unirational, as shown in the following Proposition.
\begin{prop}
    Let $ \phi: H \to G $ be a faithfully flat morphism of finite group schemes over $ k $. Assume that $ BG $ is not separably unirational. Then, $ BH $ is not separably unirational.
\end{prop}
\begin{proof}
    We prove the contrapositive. Assume that $ BH $ is separably unirational. We show that this implies that $ BG $ is separably unirational.
    Pick embeddings $ H \hookrightarrow \mathrm{GL}_m $ and $ G \hookrightarrow \mathrm{GL}_n $. We would like to relate the spaces $ \mathrm{GL}_m/H $ and $ \mathrm{GL}_n / G $. Consider the extension of the $ H $-torsor $ \mathrm{GL}_m \to \mathrm{GL}_m/H $ to a $ \mathrm{GL}_n $-torsor using the morphism $ H \to G \hookrightarrow \mathrm{GL}_n $. This gives $ X = (\mathrm{GL}_n \times \mathrm{GL}_m) / H \to \mathrm{GL}_m/H$ using the contracted product construction. Since every $ \mathrm{GL}_n $-torsor is Zariski locally trivial, $ X $ is stably birational to $ \mathrm{GL}_m/H $. Thus, it is sufficient to construct a smooth surjective morphism from $ X $ to $ \mathrm{GL}_n / G $. Let us stop here and give the diagram:
    \[
    \begin{array}{ccc}
    &X&\\
    \swarrow &&\searrow\\
    \mathrm{GL}_m/H&&\mathrm{GL}_n/G.
    \end{array}
    \]
    Let $ N = ker(\phi) $.
    In the description of $ X $, instead of directly quotienting out by $ H $, we can first quotient out by $ N $ and then quotient out by $ H/N \simeq G $. Let us first examine the quotient by $ N $. We have that $ (\mathrm{GL}_n \times \mathrm{GL}_m) / N = \mathrm{GL}_n \times (\mathrm{GL}_m / N) $. But now note that the action of $ G $ on this space is exactly the action of the contracted product using the homogenous space $ \mathrm{GL}_m / N $ equipped with the action of $ G $ (see \cite[Lemma 2.11] {Brion2017} ). Thus, the morphism $ X \to \mathrm{GL}_n/G $ fits into the following Cartesian diagram:
    \[
    \begin{tikzcd}
    \mathrm{GL}_n \times (\mathrm{GL}_m/N)
        \arrow[r, "\mathrm{pr}_1"]
        \arrow[d]
        \arrow[dr, phantom, "\lrcorner", very near start]
        & \mathrm{GL}_n \arrow[d] \\
    X \arrow[r]
        & \mathrm{GL}_n/G.
    \end{tikzcd}
    \]

    Now, $ \mathrm{GL}_m/N $ is smooth since it is the quotient of a smooth group so the map $ X \to \mathrm{GL}_n/G $ is also smooth and surjective, and we conclude.
\end{proof}

\begin{remark}
This phenomenon is a property of being separably unirational and an analogous statement in characteristic zero for retract rationality fails. For a finite group $F$, write $\mathbb C(F)$ for the invariant field of its regular representation.
Consider the group $G=C_8\rtimes D_8$ of order $64$ in \cite[Section~3.2]{KobayashiWatanabe2026}.
Here $C_8=\langle c\rangle$ and $D_8=\langle a,b\rangle$ is the dihedral group of order eight, with $a,b$ involutions acting by $aca=c^3$ and $bcb=c^5$.
The Bogomolov multiplier of $G$ is $B_0(G)\simeq C_2$, so $\mathbb C(G)$ is not retract rational \cite[Section~1]{HKK2013}.
Yet $G$ is a quotient of the regular wreath product $H=C_8\wr D_8$.
Indeed, the map $C_8^{D_8}\to C_8$ sending $(u_d)_d$ to $\prod_{d\in D_8}(d\cdot u_d)$ is $D_8$-equivariant and surjective, so it induces a surjection $H\to G$.
By Fischer's theorem, $\mathbb C(C_2)$ and $\mathbb C(C_8)$ are rational.
Since $D_8\simeq C_2\wr C_2$, two applications of the wreath product theorem of Kang and Plans \cite{KangPlans2009} show that $\mathbb C(D_8)$ and then $\mathbb C(H)$ are rational.

\end{remark}
\bibliographystyle{amsplain}
\bibliography{references}

@incollection{Kato1982,
  author = {Kato, Kazuya},
  title = {{Galois} cohomology of complete discrete valuation fields},
  booktitle = {Algebraic {K}-Theory, Part II},
  series = {Lecture Notes in Mathematics},
  volume = {967},
  publisher = {Springer},
  year = {1982},
  pages = {215--238},
  doi = {10.1007/BFb0061904}
}

@article{Teichmuller1936pAlgebren,
  author = {Teichm{\"u}ller, Oswald},
  title = {{$p$-Algebren}},
  journal = {Deutsche Mathematik},
  volume = {1},
  year = {1936},
  pages = {362--388}
}

@article{Saltman1984Noether,
  author = {Saltman, David J.},
  title = {{Noether}'s problem over an algebraically closed field},
  journal = {Invent. Math.},
  volume = {77},
  year = {1984},
  pages = {71--84},
  doi = {10.1007/BF01389135}
}

@incollection{ColliotThelene1995,
  author = {Colliot-Th{\'e}l{\`e}ne, Jean-Louis},
  title = {Birational invariants, purity and the {Gersten} conjecture},
  booktitle = {{K}-Theory and Algebraic Geometry: Connections with Quadratic Forms and Division Algebras, Part 1},
  series = {Proc. Sympos. Pure Math.},
  volume = {58},
  publisher = {American Mathematical Society},
  year = {1995},
  pages = {1--64}
}

@incollection{ColliotTheleneSansuc2007,
  author = {Colliot-Th{\'e}l{\`e}ne, Jean-Louis and Sansuc, Jean-Jacques},
  title = {The rationality problem for fields of invariants under linear algebraic groups (with special regards to the {Brauer} group)},
  booktitle = {Algebraic Groups and Homogeneous Spaces},
  publisher = {Narosa Publishing House},
  year = {2007},
  pages = {113--186}
}

@article{Bogomolov1988,
  author = {Bogomolov, F. A.},
  title = {The {Brauer} group of quotient spaces by linear group actions},
  journal = {Math. USSR-Izv.},
  volume = {30},
  number = {3},
  year = {1988},
  pages = {455--485},
  doi = {10.1070/IM1988v030n03ABEH001024}
}

@article{Peyre2008,
  author = {Peyre, Emmanuel},
  title = {Unramified cohomology of degree 3 and {Noether}'s problem},
  journal = {Invent. Math.},
  volume = {171},
  year = {2008},
  pages = {191--225},
  doi = {10.1007/s00222-007-0080-z}
}

@article{Kollar1995Nonrational,
  author = {Koll{\'a}r, J{\'a}nos},
  title = {Nonrational hypersurfaces},
  journal = {J. Amer. Math. Soc.},
  volume = {8},
  number = {1},
  year = {1995},
  pages = {241--249},
  doi = {10.1090/S0894-0347-1995-1273416-8}
}

@incollection{Merkurjev2017Invariants,
  author = {Merkurjev, Alexander S.},
  title = {Invariants of algebraic groups and retract rationality of classifying spaces},
  booktitle = {Algebraic Groups: Structure and Actions},
  series = {Proc. Sympos. Pure Math.},
  volume = {94},
  publisher = {American Mathematical Society},
  year = {2017},
  pages = {277--294},
  doi = {10.1090/pspum/094/06}
}

@article{Merkurjev2008Unramified,
  author = {Merkurjev, Alexander},
  title = {Unramified elements in cycle modules},
  journal = {J. Lond. Math. Soc.},
  volume = {78},
  number = {1},
  year = {2008},
  pages = {51--64},
  doi = {10.1112/jlms/jdn011}
}

@incollection{Schreieder2021Unramified,
  author = {Schreieder, Stefan},
  title = {Unramified cohomology, algebraic cycles and rationality},
  booktitle = {Rationality of Varieties},
  series = {Progress in Mathematics},
  volume = {342},
  publisher = {Birkh{\"a}user},
  address = {Cham},
  year = {2021},
  pages = {345--388},
  doi = {10.1007/978-3-030-75421-1_13}
}

@book{KollarSmithCorti2004,
  author = {Koll{\'a}r, J{\'a}nos and Smith, Karen E. and Corti, Alessio},
  title = {Rational and Nearly Rational Varieties},
  series = {Cambridge Studies in Advanced Mathematics},
  volume = {92},
  publisher = {Cambridge University Press},
  year = {2004},
  doi = {10.1017/CBO9780511734991}
}

@misc{stacks-project,
  author = {{The Stacks Project Authors}},
  title = {The {Stacks Project}},
  howpublished = {\url{https://stacks.math.columbia.edu}},
  year = {2026}
}

@inproceedings{Schreieder2026,
  author = {Schreieder, Stefan},
  title = {Rationality of hypersurfaces},
  booktitle = {Proceedings of the International Congress of Mathematicians 2026},
  volume = {3},
  publisher = {SIAM},
  year = {2026},
  pages = {637--658},
  doi = {10.1137/25M1806454}
}

@article{Scavia2020Noether,
  author = {Scavia, Federico},
  title = {On the {Noether} problem for torsion subgroups of tori},
  journal = {Pacific J. Math.},
  volume = {306},
  number = {2},
  year = {2020},
  pages = {699--719},
  doi = {10.2140/pjm.2020.306.699}
}

@article{Otabe2025,
  author = {Otabe, Shusuke},
  title = {On retract rationality for finite connected group schemes},
  journal = {Transform. Groups},
  volume = {31},
  year = {2026},
  pages = {3365--3395},
  doi = {10.1007/s00031-025-09918-y}
}

@misc{majumder2025kato,
  author = {Majumder, Subhadip},
  title = {On {Kato}'s ramification filtration},
  year = {2025},
  howpublished = {arXiv:2501.00931},
  doi = {10.48550/arXiv.2501.00931}
}

@article{reichstein2020special,
  author = {Reichstein, Zinovy and Tossici, Dajano},
  title = {Special groups, versality and the {Grothendieck--Serre} conjecture},
  journal = {Doc. Math.},
  volume = {25},
  year = {2020},
  pages = {171--188},
  doi = {10.4171/DM/743}
}

@article{KangPlans2009,
  author = {Kang, Ming-chang and Plans, Bernat},
  title = {Reduction theorems for {Noether}'s problem},
  journal = {Proc. Amer. Math. Soc.},
  volume = {137},
  number = {6},
  pages = {1867--1874},
  year = {2009},
  doi = {10.1090/S0002-9939-09-09608-7}
}

@article{KobayashiWatanabe2026,
  author = {Kobayashi, Ryohei and Watanabe, Haruki},
  title = {Projective representations, {Bogomolov} multiplier, and their applications in physics},
  journal = {Int. J. Theor. Phys.},
  volume = {65},
  pages = {65},
  year = {2026},
  doi = {10.1007/s10773-025-06215-y}
}

@article{brion2013homogeneous,
  author  = {Brion, Michel},
  title   = {Homogeneous projective bundles over abelian varieties},
  journal = {Algebra \& Number Theory},
  volume  = {7},
  number  = {10},
  year    = {2013},
  pages   = {2475--2510},
  doi     = {10.2140/ant.2013.7.2475}
}

@incollection{wodzicki2011psymbols,
  author    = {Wodzicki, Mariusz},
  title     = {Algebras of {$p$}-symbols, noncommutative {$p$}-residue, and the {Brauer} group},
  booktitle = {Noncommutative Geometry and Global Analysis},
  series    = {Contemporary Mathematics},
  volume    = {546},
  publisher = {American Mathematical Society},
  address   = {Providence, RI},
  year      = {2011},
  pages     = {283--304},
  url       = {https://math.berkeley.edu/~wodzicki/prace/Henrifest.pdf}
}

@misc{beli2018analogues,
  author        = {Beli, Constantin-Nicolae},
  title         = {Analogues of the {$p^n$}th {Hilbert} symbol in characteristic {$p$} (updated)},
  year          = {2018},
  howpublished  = {arXiv:1707.00689v3},
  url           = {https://arxiv.org/abs/1707.00689v3}
}

@book{GilleSzamuely2017,
  author    = {Gille, Philippe and Szamuely, Tam{\'a}s},
  title     = {Central Simple Algebras and {Galois} Cohomology},
  edition   = {Second},
  series    = {Cambridge Studies in Advanced Mathematics},
  volume    = {165},
  publisher = {Cambridge University Press},
  address   = {Cambridge},
  year      = {2017},
  doi       = {10.1017/9781316661277}
}

@misc{Resolutions2026,
  author = {Bhatt, Bhargav and Koll{\'a}r, J{\'a}nos},
  title = {Resolutions},
  year = {2026},
  howpublished = {\url{https://www.math.ias.edu/~bhatt/resolutions/index.html}},
  note = {Announcement of material submitted anonymously, December 6, 2026, updated December 8, 2026}
}

@article{CTO1989,
  author = {Colliot-Th{\'e}l{\`e}ne, Jean-Louis and Ojanguren, Manuel},
  title = {Vari{\'e}t{\'e}s unirationnelles non rationnelles: au-del{\`a} de l'exemple d'{Artin} et {Mumford}},
  journal = {Invent. Math.},
  volume = {97},
  year = {1989},
  pages = {141--158},
  doi = {10.1007/BF01850658}
}

@article{AmbrosiValloni2025,
  author = {Ambrosi, Emiliano and Valloni, Domenico},
  title = {Reduction modulo {$p$} of {Noether}'s problem},
  journal = {Algebra \& Number Theory},
  volume = {19},
  number = {12},
  year = {2025},
  pages = {2359--2367},
  doi = {10.2140/ant.2025.19.2359}
}

@article{HKK2013,
  author = {Hoshi, Akinari and Kang, Ming-chang and Kunyavskii, Boris E.},
  title = {{Noether}'s problem and unramified {Brauer} groups},
  journal = {Asian J. Math.},
  volume = {17},
  number = {4},
  year = {2013},
  pages = {689--714},
  doi = {10.4310/AJM.2013.v17.n4.a8}
}

@article{Brion2017,
  author  = {Brion, Michel},
  title   = {Algebraic group actions on normal varieties},
  journal = {Transactions of the Moscow Mathematical Society},
  volume  = {78},
  pages   = {85--107},
  year    = {2017},
  doi     = {10.1090/mosc/263}
}
\end{document}